\documentclass[12pt,reqno]{amsart}

\usepackage{amsmath,amssymb,amsthm,mathtools}
\usepackage[T1]{fontenc}
\usepackage{lmodern}
\usepackage{mathrsfs}
\usepackage{array,blkarray}

\usepackage[dvipsnames]{xcolor}
\usepackage{graphicx,tikz,subcaption}
\usepackage{tipa,calc}

\usepackage{microtype}
\usepackage{etoolbox}

\usepackage[hidelinks]{hyperref}

\makeatletter

\patchcmd{\section}
  {\normalfont\scshape\centering}
  {\normalfont\bfseries\centering}{}{}

\@namedef{subjclassname@2020}{%
  \textup{2020} Mathematics Subject Classification}

\renewcommand{\@settitle}{%
  \begin{center}
    \Large\bfseries
    \@title\par
  \end{center}
}

\patchcmd{\@setauthors}
  {\MakeUppercase{\authors}}
  {\authors}{}{}

\patchcmd{\@setauthors}
  {\footnotesize}
  {\small}{}{}

\makeatother

\title[Vexillarity and minimality]{Vexillary partial permutations and minimality of matrix Schubert varieties}
\author[J. Lee]{Jaehoon Lee}
\address[]{Jaehoon Lee, Department of Mathematics, The Chinese University of Hong Kong, Shatin, N.T., Hong Kong}
\email{jaehoonlee@cuhk.edu.hk}

\author[S. Park]{Sangwoo Park}
\address[]{Sangwoo Park, Innovation Center for MathScience Research \& Education, Pusan National University, Busan 46241, Republic of Korea}
\email{s.w.park@pusan.ac.kr}

\author[E. Yeon]{Eungbeom Yeon}
\address[]{Eungbeom Yeon, Department of Mathematics and Institute of Mathematical Sciences, Pusan National University, Busan 46241, Republic of Korea}
\email{ebeom.yeon@pusan.ac.kr}

\allowdisplaybreaks

\begin{document}

\theoremstyle{plain}
\newtheorem{theorem}{Theorem}[section]
\newtheorem{thm}[theorem]{Theorem}
\newtheorem{lemma}[theorem]{Lemma}
\newtheorem{cor}[theorem]{Corollary}
\newtheorem{prop}[theorem]{Proposition}
\newtheorem*{conj}{Conjecture}
\newtheorem*{mainthm1}{Main Theorem}
\newtheorem*{mainthm2}{Theorem 2}
\newtheorem*{mainthm3}{Theorem 3}

\theoremstyle{definition}
\newtheorem{Ex}[theorem]{Example}
\newtheorem{Def}[theorem]{Definition}
\newtheorem{Question}[theorem]{Question}

\theoremstyle{remark}
\newtheorem{rmk}[theorem]{Remark}

\numberwithin{equation}{section}

\newcommand{\RNum}[1]{\uppercase\expandafter{\romannumeral #1\relax}}
\newcommand{\R}{\mathbb{R}}
\newcommand{\C}{\mathbb{C}}
\newcommand{\grad}{\nabla}
\newcommand{\laplacian}{\Delta}
\newcommand{\tgamma}{\tilde{\gamma}}
\newcommand{\ttau}{\tilde{\tau}}
\newcommand{\pp}{\Phi}
\newcommand{\tkappa}{\tilde{\kappa}}
\renewcommand{\d}{\textup{d}}

\newlength{\mywidth}

\newcommand\bigfrown[2][\textstyle]{\ensuremath{%
  \array[b]{c}
    \text{\resizebox{\mywidth}{.7ex}{$#1\frown$}}\\[-1.3ex]
    #1#2
  \endarray}}

\newcommand{\arc}[1]{{%
  \setbox9=\hbox{#1}%
  \ooalign{\resizebox{\wd9}{\height}
    {\texttoptiebar{\phantom{A}}}\cr#1}}}

\newcommand\buildcirclepm[1]{%
  \begin{tikzpicture}[
    baseline=(X.base), inner sep=-0.1, outer sep=-2
  ]
    \node[draw,circle] (X)
      {\footnotesize\raisebox{1ex}{$#1\pm$}};
  \end{tikzpicture}%
}

\newcommand{\introheading}[1]{%
  \par\smallskip
  \noindent\textbf{#1.}%
}


\begin{abstract}
We establish the equivalence between the vexillarity of partial permutations and the minimality of their associated real matrix Schubert varieties. The proof also yields an algebraic characterization of vexillarity in terms of ideal membership in Schubert determinantal ideals. We further show that certain curvature quantities at partial permutation matrices admit combinatorial interpretations in terms of counts of the patterns $2143$ and $132$. In particular, we obtain a differential-geometric reformulation of Weigandt's lower bound for the sum of the coefficients of a Schubert polynomial.
\end{abstract}

\maketitle

\section{Introduction}\label{intro}
\setcounter{equation}{0}
We establish a new connection between minimal submanifold theory and algebraic combinatorics through the geometry of matrix Schubert varieties. Introduced by Fulton \cite{Ful} in the study of degeneracy loci, these varieties consist of matrices satisfying rank conditions on their northwest submatrices. We show that the minimality of real matrix Schubert varieties can be completely characterized in purely combinatorial terms.

Let $\mathfrak{M}_{m,n}(\mathbb{R})$ denote the space of real $m\times n$ matrices equipped with the inner product $\langle A, B\rangle:=\operatorname{tr}(A^T B)$. We write $r_A(p,q)$ for the rank of the northwest $p\times q$ submatrix of $A\in\mathfrak{M}_{m,n}(\mathbb{R})$, where $1\leq p\leq m$ and $1\leq q\leq n$. Given a partial permutation $\omega\in\mathfrak{M}_{m,n}(\mathbb{R})$, the associated real matrix Schubert variety is defined by
\begin{align*}
\overline{X}_{\omega}:=\{ A\in\mathfrak{M}_{m,n}(\mathbb{R})\mid r_A(p,q)\leq r_{\omega}(p,q)\text{ for all }1\leq p\leq m, 1\leq q\leq n\}.
\end{align*} 
The subset 
\begin{align*}
X_{\omega}:=\{ A\in\mathfrak{M}_{m,n}(\mathbb{R})\mid r_A(p,q)= r_{\omega}(p,q)\text{ for all }1\leq p\leq m, 1\leq q\leq n\}
\end{align*} 
is open and dense in $\overline{X}_{\omega}$ and is a smooth submanifold of $\mathfrak{M}_{m,n}(\mathbb{R})$. For further details on matrix Schubert varieties, see \cite{Ful, KM, MS}.

In \cite{LPY}, we initiated the study of the minimality of real matrix Schubert varieties to extend earlier results for determinantal varieties \cite{BCH, Koz}. We showed that a necessary condition for minimality is that the associated partial permutation be vexillary (see Definition \ref{vexillary}) and conjectured that this condition is also sufficient. The conjecture was verified in several special cases.

Our main result establishes the conjecture in full generality.
\begin{mainthm1}
Let $\omega\in\mathfrak{M}_{m,n}(\mathbb{R})$ be a partial permutation. Then $X_\omega$ is a minimal submanifold of $\mathfrak{M}_{m,n}(\mathbb{R})$ if and only if $\omega$ is vexillary.
\end{mainthm1}

This classification gives a large family of nontrivial examples of minimal submanifolds in Euclidean spaces. Their closures exhibit diverse singularity structures, which can be studied using established algebraic and combinatorial methods for matrix Schubert varieties (see \cite{KM,KMY}). Now that minimality has been characterized, it is natural to ask which of these varieties are area-minimizing and whether their singularities persist under perturbations.

The proof also has algebraic consequences. In particular, our geometric arguments yield a characterization of vexillarity in terms of the membership of certain polynomials involving minors in the corresponding Schubert determinantal ideals (Theorem \ref{thm42}). Finding purely algebraic proofs or combinatorial interpretations of these ideal membership results would be of independent interest and could lead to further applications.

More broadly, the equivalence between minimality and vexillarity suggests that existing results on vexillary permutations may admit differential-geometric interpretations and that, conversely, geometric problems may be approached using methods from algebraic combinatorics. In this direction, we express the squared norm of the third-order covariant derivative of the mean curvature vector at $\omega\in X_\omega$ in terms of counts of the $2143$-pattern in its extension (Theorem \ref{thm53}). The resulting identity also provides an alternative proof of the necessity of vexillarity for minimality. 

We further relate the squared norm of the second fundamental form and the scalar curvature at $\omega\in X_\omega$ to counts of the $132$-pattern (Theorem \ref{thm55}). This leads to a differential-geometric reformulation of Weigandt's lower bound for the sum of the coefficients of a Schubert polynomial (Corollary \ref{cor56}).

The paper is organized as follows. In Section \ref{sec2}, we recall some background on vexillary partial permutations. Section \ref{sec3} is devoted to the proof of the main theorem. In Section \ref{sec4}, we establish an algebraic characterization of vexillarity. Finally, in Section \ref{sec5}, we relate various curvature quantities to pattern counts.

\section*{Acknowledgements}
JL was supported substantially by research grants from the Research Grants Council of the Hong Kong Special Administrative Region, China [Project No.: CUHK 14306624]. SP was supported by National Research Foundation of Korea RS-2026-25559291. EY was supported by National Research Foundation of Korea NRF-2022R1C1C2013384. 

\introheading{On the use of AI}\enspace While we were seeking orthonormal bases consisting of rank-one matrices, ChatGPT (GPT-6) drew our attention to the fact that the rows of the Rothe diagram of a vexillary permutation are totally ordered by inclusion. It then pointed out that this property allows the rows and columns to be rearranged into the form of a Young diagram, making it possible to apply the Gram--Schmidt process. In the course of simplifying our earlier proof of necessity, ChatGPT also observed that the third-order derivative of the mean curvature vector along certain straight lines can be nonzero. Through further discussions with ChatGPT, we generalized this observation and developed the remaining results in Section \ref{sec5}. ChatGPT was also used to search the literature and improve the English exposition. The authors take full responsibility for the mathematical content of the paper.

\section{Vexillary partial permutations}\label{sec2}
\setcounter{equation}{0}
We recall some background on partial permutations. A matrix $\omega\in\mathfrak{M}_{m,n}(\mathbb{R})$ is called a partial permutation if its entries are either $0$ or $1$ and each row and column contains at most one entry equal to $1$. When $m=n$ and each row and column contains exactly one such entry, it is called a permutation matrix. Let $S_n$ denote the symmetric group on $[1,n]:=\{1,\ldots,n\}$. We identify each permutation $\sigma\in S_n$ with the permutation matrix having a $1$ at each position $(i,\sigma(i))$ and zeros elsewhere.

Following \cite{Ful}, we extend each partial permutation $\omega\in\mathfrak{M}_{m,n}(\mathbb{R})$ to the unique permutation $\widetilde{\omega}\in\mathfrak{M}_{m+n,m+n}(\mathbb{R})$ whose northwest $m\times n$ submatrix is $\omega$ and which satisfies 
\begin{align*}
\widetilde{\omega}(i)<\widetilde{\omega}(i+1)
\quad\text{if}\quad i>m,\quad
\widetilde{\omega}^{-1}(j)<\widetilde{\omega}^{-1}(j+1)
\quad\text{if}\quad j>n.
\end{align*}
We refer to $\widetilde{\omega}$ as the extension of $\omega$.

The Rothe diagram of a permutation $\sigma\in\mathfrak{M}_{n,n}(\mathbb{R})$ is defined by
\begin{align*}
\mathcal{D}(\sigma):=\left\{(i,j)\in [1,n]\times [1,n]\mid\sigma(i)>j\text{ and }\sigma^{-1}(j)>i\right\}.
\end{align*}
For a partial permutation $\omega\in\mathfrak{M}_{m,n}(\mathbb{R})$, we set $\mathcal{D}(\omega):=\mathcal{D}(\widetilde{\omega})$. The defining properties of $\widetilde{\omega}$ imply that 
\begin{align*}
\mathcal{D}(\omega)\subseteq [1,m]\times [1,n].
\end{align*}
Equivalently, $\mathcal{D}(\omega)$ consists of the positions remaining after removing each $1$ in $\omega$ together with all positions to its right in the same row and below it in the same column. We denote the complement of $\mathcal{D}(\omega)$ in $[1,m]\times [1,n]$ by $\mathcal{D}(\omega)^c$.

\begin{Def}\label{vexillary}
A partial permutation $\omega\in\mathfrak{M}_{m,n}(\mathbb{R})$ is called \emph{vexillary} if its extension $\widetilde{\omega}$ avoids the $2143$-pattern. That is, there exist no indices $i_1<i_2<i_3<i_4$ satisfying 
\begin{align*}
\widetilde{\omega}(i_2)<\widetilde{\omega}(i_1)<\widetilde{\omega}(i_4)<\widetilde{\omega}(i_3).
\end{align*}
\end{Def}

For each $i\in [1,m]$, we denote by
\begin{align*}
\mathcal{D}_i(\omega):=\left\{j\in [1,n]\mid (i,j)\in\mathcal{D}(\omega)\right\}
\end{align*}
the set of column indices in the $i$-th row of the Rothe diagram. Vexillarity can also be characterized in terms of these sets (see \cite[(1.27)]{Mac}). For completeness, we include a proof in the setting of partial permutations.
\begin{lemma}
A partial permutation $\omega$ is vexillary if and only if the sets $\mathcal{D}_i(\omega)$ are totally ordered by inclusion.
\end{lemma}
\begin{proof}
Suppose that $\mathcal{D}_a(\omega)$ and $\mathcal{D}_b(\omega)$ are not comparable with respect to inclusion for some $a<b$. Choose $c\in \mathcal{D}_a(\omega)\setminus \mathcal{D}_b(\omega)$ and $d\in \mathcal{D}_b(\omega)\setminus \mathcal{D}_a(\omega)$. Since $(b,d)\in\mathcal{D}(\omega)$, we have $\widetilde{\omega}(b)>d$ and $\widetilde{\omega}^{-1}(d)>b$. As $d\not\in\mathcal{D}_a(\omega)$ and $\widetilde{\omega}^{-1}(d)>a$, it follows that $\widetilde{\omega}(a)<d$. The condition $c\in\mathcal{D}_a(\omega)$ gives $c<\widetilde{\omega}(a)$ and $a<\widetilde{\omega}^{-1}(c)$. Since $c\not\in\mathcal{D}_b(\omega)$ and $c<\widetilde{\omega}(b)$, we obtain $\widetilde{\omega}^{-1}(c)<b$. Thus,
\begin{align*}
a<\widetilde{\omega}^{-1}(c)<b<\widetilde{\omega}^{-1}(d)\quad\text{and}\quad
c<\widetilde{\omega}(a)<d<\widetilde{\omega}(b),
\end{align*}
which shows that $\widetilde{\omega}$ contains a $2143$-pattern.

Conversely, suppose that $\widetilde{\omega}$ contains a $2143$-pattern at indices $i_1<i_2<i_3<i_4$. Since $(i_3,\widetilde{\omega}(i_4))\in\mathcal{D}(\widetilde{\omega})=\mathcal{D}(\omega)$, we have $i_3\leq m$ and $\widetilde{\omega}(i_4)\leq n$. Moreover, 
\begin{align*}
\widetilde{\omega}(i_2)\in\mathcal{D}_{i_1}(\omega)\setminus\mathcal{D}_{i_3}(\omega),\quad \widetilde{\omega}(i_4)\in\mathcal{D}_{i_3}(\omega)\setminus\mathcal{D}_{i_1}(\omega).
\end{align*}
Hence $\mathcal{D}_{i_1}(\omega)$ and $\mathcal{D}_{i_3}(\omega)$ are not comparable with respect to inclusion. This completes the proof.
\end{proof}
In particular, for a vexillary partial permutation, both the Rothe diagram and its complement can be rearranged into Young diagrams by suitable permutations of rows and columns. This observation will be used in the next section to construct orthonormal bases consisting of rank-one matrices for both the tangent and normal spaces.

\section{Proof of the main theorem}\label{sec3}
\setcounter{equation}{0}
Let $B_m^{-}$ and $B_n^{+}$ denote the groups of invertible lower triangular $m\times m$ matrices and invertible upper triangular $n\times n$ matrices, respectively. We recall that $X_\omega$ is given by the orbit $B_m^{-}\omega B_n^{+}$ (see \cite{Ful}). This orbit description allows us to express the tangent and normal spaces of $X_\omega$ in terms of the Rothe diagram of $\omega$.

For each $(i,j)\in [1,m]\times [1,n]$, let $E_{ij}\in\mathfrak{M}_{m,n}(\mathbb{R})$ be the matrix whose $(i,j)$-entry is $1$ and whose other entries are zero. We also use this notation in other dimensions. Given a subset $T\subseteq [1,m]\times [1,n]$, we write
\begin{align*}
\mathcal{E}_T:=\operatorname{span}\left\{E_{ij}\mid (i,j)\in T\right\}.
\end{align*}

\begin{lemma}\label{lem31}
Let $\omega\in\mathfrak{M}_{m,n}(\mathbb{R})$ be a partial permutation and write $A=L\omega U\in X_\omega$, where $L\in B_m^{-}$ and $U\in B_n^{+}$. Then the tangent and normal spaces of $X_\omega$ at $A$ are given by
\begin{align*}
T_AX_\omega=L\mathcal{E}_{\mathcal{D}(\omega)^c}U,\quad N_AX_\omega=(L^{-1})^T\mathcal{E}_{\mathcal{D}(\omega)}(U^{-1})^T.
\end{align*}
\end{lemma}
\begin{proof}
Since $X_\omega$ is a locally closed orbit, its tangent space at $\omega$ is the image of the differential of the orbit map $(\lambda,\mu)\mapsto \lambda\omega\mu$ at the identity. Hence, the tangent vectors at $\omega$ are precisely the matrices of the form $B\omega+\omega C$, where $B\in\mathfrak{M}_{m,m}(\mathbb{R})$ is lower triangular and $C\in\mathfrak{M}_{n,n}(\mathbb{R})$ is upper triangular.

For each $i\in [1,m]$ with $\widetilde{\omega}(i)\leq n$, we have
\begin{align*}
E_{ai}\omega=E_{a\widetilde{\omega}(i)},\quad \omega E_{\widetilde{\omega}(i)b}=E_{ib},
\end{align*}
for $i\leq a\leq m$ and $\widetilde{\omega}(i)\leq b\leq n$. By the description of the Rothe diagram, every matrix $E_{ij}$ with $(i,j)\in\mathcal{D}(\omega)^c$ can be obtained in this way. It follows that $\mathcal{E}_{\mathcal{D}(\omega)^c}\subseteq T_\omega X_\omega$. We recall that $X_\omega$ has codimension $|\mathcal{D}(\omega)|$ (see \cite[Proposition 3.3(c)]{Ful}). Thus, both spaces have the same dimension, and we obtain
\begin{align*}
T_\omega X_\omega=\mathcal{E}_{\mathcal{D}(\omega)^c}.
\end{align*}
The orthogonal complement of $T_\omega X_\omega$ is therefore given by
\begin{align*}
N_\omega X_\omega=\mathcal{E}_{\mathcal{D}(\omega)}.
\end{align*}

The linear isomorphism $V\mapsto LVU$ preserves $X_\omega$ and sends $\omega$ to $A$. Consequently,
\begin{align*}
T_AX_\omega=LT_\omega X_\omega U=L\mathcal{E}_{\mathcal{D}(\omega)^c}U.
\end{align*}
Taking the orthogonal complement gives
\begin{align*}
N_A X_\omega=(L^{-1})^TN_\omega X_\omega(U^{-1})^T=(L^{-1})^T\mathcal{E}_{\mathcal{D}(\omega)}(U^{-1})^T.
\end{align*}
This completes the proof.
\end{proof}

When $\omega$ is vexillary, the Young diagram structure described at the end of Section \ref{sec2} enables us to construct orthonormal bases via the Gram--Schmidt process.
\begin{lemma}\label{lem32}
Let $\omega\in\mathfrak{M}_{m,n}(\mathbb{R})$ be a vexillary partial permutation. For each $A\in X_\omega$, there exist orthogonal matrices $Q_1\in O(m)$ and $Q_2\in O(n)$ such that
\begin{align*}
T_AX_\omega=Q_1\mathcal{E}_{\mathcal{D}(\omega)^c}Q_2^T,\quad N_AX_\omega=Q_1\mathcal{E}_{\mathcal{D}(\omega)}Q_2^T.
\end{align*}
In particular, the tangent and normal spaces of $X_\omega$ at $A$ admit orthonormal bases consisting of rank-one matrices.
\end{lemma}
\begin{proof}
Write $A=L\omega U$, where $L\in B_m^{-}$ and $U\in B_n^{+}$. Let $a_i=Le_i$ and $b_j=U^Te_j$, where $e_i$ and $e_j$ are the standard basis vectors of $\mathbb{R}^m$ and $\mathbb{R}^n$, respectively. By Lemma \ref{lem31},
\begin{align*}
T_AX_\omega =\operatorname{span}\{ a_ib_j^T\mid (i,j)\in\mathcal{D}(\omega)^c\}.
\end{align*}

Since $\omega$ is vexillary, $\mathcal{D}(\omega)^c$ can be rearranged into a Young diagram. Hence, there exist orderings $i_1,\ldots, i_m$ of the row indices and $j_1,\ldots, j_n$ of the column indices such that if $(i_k, j_l)\in\mathcal{D}(\omega)^c$, then
\begin{align}\label{reordering}
(i_p,j_q)\in\mathcal{D}(\omega)^c\quad\text{for all }p\leq k\text{ and }q\leq l.
\end{align}

Applying the Gram--Schmidt process to $a_{i_1},\ldots, a_{i_m}$ and $b_{j_1},\ldots,b_{j_n}$ in the given orders, we obtain orthonormal bases $u_{i_1},\ldots, u_{i_m}$ and $v_{j_1},\ldots, v_{j_n}$, respectively. These bases satisfy
\begin{align*}
u_{i_k}\in\operatorname{span}\{a_{i_1},\ldots,a_{i_k}\},\quad v_{j_l}\in\operatorname{span}\{b_{j_1},\ldots, b_{j_l}\}.
\end{align*}
It follows that
\begin{align*}
u_{i_k}v_{j_l}^T\in\operatorname{span}\{ a_{i_p}b_{j_q}^T\mid p\leq k\text{ and } q\leq l\}.
\end{align*}
Together with (\ref{reordering}), this implies that $u_iv_j^T\in T_A X_\omega$ whenever $(i,j)\in \mathcal{D}(\omega)^c$.

Since the matrices $u_iv_j^T$ form an orthonormal basis of $\mathfrak{M}_{m,n}(\mathbb{R})$, a dimension count gives
\begin{align*}
T_AX_\omega =\operatorname{span}\{ u_iv_j^T\mid (i,j)\in\mathcal{D}(\omega)^c\}.
\end{align*}
Taking the orthogonal complement yields
\begin{align*}
N_AX_\omega =\operatorname{span}\{ u_iv_j^T\mid (i,j)\in\mathcal{D}(\omega)\}.
\end{align*}
The lemma follows by setting $Q_1=(u_1,\ldots,u_m)$ and $Q_2=(v_1,\ldots,v_n)$.
\end{proof}

\begin{lemma}\label{lem33}
Let $\omega\in\mathfrak{M}_{m,n}(\mathbb{R})$ be a partial permutation and $A\in X_\omega$. If $V\in T_AX_\omega$ has rank one, then $A+tV\in X_\omega$ for sufficiently small $|t|$.
\end{lemma}
\begin{proof}
Fix $(p,q)\in [1,m]\times [1,n]$. Since $V$ has rank one, every minor of the northwest $p\times q$ submatrix of $A+tV$ is an affine function of $t$. Indeed, by the multilinearity of the determinant, all terms involving two or more columns from $V$ vanish.

Since $A\in X_\omega$ and $V\in T_A X_\omega$, every minor of size $r_\omega(p,q)+1$ of the northwest $p\times q$ submatrix of $A+tV$ vanishes at $t=0$ together with its first derivative. Each such minor must therefore vanish identically in $t$. Thus,
\begin{align*}
r_{A+tV}(p,q)\leq r_\omega (p,q).
\end{align*}

Equality holds for sufficiently small $|t|$, since any minor that is nonzero at $A$ remains nonzero near $A$. As there are only finitely many rank conditions, we conclude that $A+tV\in X_\omega$ for sufficiently small $|t|$.
\end{proof}

We are now ready to prove the main theorem.
\begin{proof}[Proof of the main theorem]
The necessity of vexillarity for minimality was established in \cite[Theorem 4.1]{LPY}. Section \ref{sec5} provides both a simplified version of the original proof and an alternative proof based on higher-order covariant derivatives of the mean curvature vector.

Suppose that $\omega$ is vexillary and let $A\in X_\omega$. By Lemma \ref{lem32}, there exists an orthonormal basis $\{V_1,\ldots, V_k\}$ of $T_AX_\omega$ consisting of rank-one matrices, where $k=mn-|\mathcal{D}(\omega)|$. Lemma \ref{lem33} ensures that $A+tV_i\in X_\omega$ for every $i$ and all sufficiently small $|t|$. Consequently, the second fundamental form $\mathrm{II}$ of $X_\omega$ in $\mathfrak{M}_{m,n}(\mathbb{R})$ satisfies $\mathrm{II}_A(V_i,V_i)=0$ for every $i\in [1,k]$. Thus, the mean curvature vector of $X_\omega$ vanishes at $A$. Since $A$ was arbitrary, $X_\omega$ is minimal. 
\end{proof}

\section{An algebraic characterization}\label{sec4}
\setcounter{equation}{0}
Let $\omega\in\mathfrak{M}_{m,n}(\mathbb{R})$ be a partial permutation and $\mathbb{X}=(x_{ij})$ the $m\times n$ matrix of variables. We denote by $I_\omega$ the Schubert determinantal ideal in $\mathbb{R}[x_{11},\ldots,x_{mn}]$ generated by all minors of size $r_\omega(p,q)+1$ of the northwest $p\times q$ submatrix of $\mathbb{X}$, for all $1\leq p\leq m$ and $1\leq q\leq n$.

For each $(\alpha,\beta)\in\mathcal{D}(\omega)$, define
\begin{align*}
\mathcal{R}(\alpha,\beta):=\{i\in [1,\alpha]\mid \widetilde{\omega}(i)\leq\beta\},\quad \mathcal{C}(\alpha,\beta):=\{j\in [1,\beta]\mid \widetilde{\omega}^{-1}(j)\leq\alpha\}.
\end{align*}
We note that $|\mathcal{R}(\alpha,\beta)|=|\mathcal{C}(\alpha,\beta)|=r_\omega(\alpha,\beta)$. With this notation, we set
\begin{align*}
f_{(\alpha,\beta)}:=\operatorname{det}\left(\mathbb{X}|_{\mathcal{R}(\alpha,\beta)\cup\{\alpha\},\mathcal{C}(\alpha,\beta)\cup\{\beta\}}\right),
\end{align*}
where $\mathbb{X}|_{R,C}$ denotes the submatrix of $\mathbb{X}$ with row indices in $R$ and column indices in $C$. By construction, $f_{(\alpha,\beta)}\in I_\omega$.

It was shown in \cite{LPY} that the set
\begin{align*}
\{\overline{\nabla}f_{(\alpha,\beta)}(A)\mid (\alpha,\beta)\in\mathcal{D}(\omega)\}
\end{align*}
forms a basis of $N_AX_\omega$ for every $A\in X_\omega$, where $\overline{\nabla}$ denotes the Euclidean connection in $\mathfrak{M}_{m,n}(\mathbb{R})$. Since each $f_{(\alpha,\beta)}$ is harmonic, the minimality of $X_\omega$ is equivalent to
\begin{align}\label{trhess}
\operatorname{tr}_{N_AX_\omega}\operatorname{Hess}f_{(\alpha,\beta)}(A)=0
\end{align}
for every $A\in X_\omega$ and $(\alpha,\beta)\in\mathcal{D}(\omega)$ (see \cite[Proposition 2.10 and Lemma 2.11]{LPY}).

This normal frame also provides an algebraic expression for the trace. Let $N$ be the $mn\times |\mathcal{D}(\omega)|$ matrix whose columns are the gradients $\overline{\nabla}f_{(\alpha,\beta)}$, expressed with respect to the basis $\{E_{ij}\}$. The rows and columns of $N$ are indexed lexicographically by $[1,m]\times [1,n]$ and $\mathcal{D}(\omega)$, respectively. We set
\begin{align*}
G:=N^TN,\quad P:=NG^{-1}N^T.
\end{align*}
For every $A\in X_\omega$, $G(A)$ is positive definite and $P(A)$ represents the orthogonal projection onto $N_AX_\omega$. We use the same notation $P(A)$ for the corresponding linear operator on $\mathfrak{M}_{m,n}(\mathbb{R})$. The matrix
\begin{align*}
\widetilde{P}:=N\operatorname{adj}(G)N^T,
\end{align*}
where $\operatorname{adj}(G)$ denotes the adjugate matrix of $G$, has polynomial entries and satisfies $\widetilde{P}=\left(\operatorname{det}G\right)P$ on $X_\omega$. 

Let $\widetilde{P}_{ij,kl}$ denote the entry of $\widetilde{P}$ in row $(i,j)$ and column $(k,l)$, and define 
\begin{align*}
\mathcal{K}_{ij,kl}:=\widetilde{P}_{ij,kl}-\widetilde{P}_{il,kj}\in\mathbb{R}[x_{11},\ldots, x_{mn}].
\end{align*}
When $\mathcal{D}(\omega)=\emptyset$, we set $P=\widetilde{P}=0$.

\begin{lemma}\label{lem41}
For each $A\in X_\omega$ and $(\alpha,\beta)\in\mathcal{D}(\omega)$, we have
\begin{align*}
\operatorname{tr}_{N_AX_\omega}\operatorname{Hess}f_{(\alpha,\beta)}(A)=\frac{2}{\operatorname{det}G(A)}\sum_{i<k}\sum_{j<l}\mathcal{K}_{ij,kl}(A)\frac{\partial^2 f_{(\alpha,\beta)}}{\partial x_{ij}\partial x_{kl}}(A).
\end{align*}
\end{lemma}
\begin{proof}
Since $P(A)$ represents the orthogonal projection onto $N_AX_\omega$, we have
\begin{align*}
\operatorname{tr}_{N_AX_\omega}\operatorname{Hess}f_{(\alpha,\beta)}(A)=\sum_{i,j,k,l}P_{ij,kl}(A)\frac{\partial^2 f_{(\alpha,\beta)}}{\partial x_{ij}\partial x_{kl}}(A).
\end{align*}
As $f_{(\alpha,\beta)}$ is a minor, its second-order derivatives satisfy
\begin{align*}
\frac{\partial^2f_{(\alpha,\beta)}}{\partial x_{ij}\partial x_{kl}}=-\frac{\partial^2f_{(\alpha,\beta)}}{\partial x_{il}\partial x_{kj}},
\end{align*}
and both sides vanish whenever $i=k$ or $j=l$. Using this identity and the symmetry of $P$, we obtain
\begin{align*}
\operatorname{tr}_{N_AX_\omega}\operatorname{Hess}f_{(\alpha,\beta)}(A)=2\sum_{i<k}\sum_{j<l}\left(P_{ij,kl}(A)-P_{il,kj}(A)\right)\frac{\partial^2 f_{(\alpha,\beta)}}{\partial x_{ij}\partial x_{kl}}(A).
\end{align*}
The desired identity follows from the definitions of $\widetilde{P}$ and $\mathcal{K}_{ij,kl}$.
\end{proof}

We now establish the following algebraic characterization of vexillarity.

\begin{thm}\label{thm42}
Let $\omega\in\mathfrak{M}_{m,n}(\mathbb{R})$ be a partial permutation. Then $\omega$ is vexillary if and only if $\mathcal{K}_{ij,kl}\in I_\omega$ for all $1\leq i<k\leq m$ and $1\leq j<l\leq n$.
\end{thm}
\begin{proof}
Suppose that $\omega$ is vexillary and let $A\in X_\omega$. By Lemma \ref{lem32}, the normal space $N_AX_\omega$ admits an orthonormal basis of the form
\begin{align*}
\{u_\alpha v_\beta^T\mid (\alpha,\beta)\in\mathcal{D}(\omega)\}.
\end{align*}
Since $P(A)$ is the orthogonal projection onto $N_AX_\omega$, we have
\begin{align*}
P(A)(E_{kl})=\sum_{(\alpha,\beta)\in\mathcal{D}(\omega)}\langle u_\alpha v_\beta^T, E_{kl}\rangle u_\alpha v_\beta^T.
\end{align*}
It follows that
\begin{align*}
P_{ij,kl}(A)&=\langle E_{ij}, P(A)(E_{kl})\rangle\\
&=\sum_{(\alpha,\beta)\in\mathcal{D}(\omega)}\langle u_\alpha v_\beta^T, E_{ij}\rangle \langle u_\alpha v_\beta^T, E_{kl}\rangle \\
&=\sum_{(\alpha,\beta)\in\mathcal{D}(\omega)}(u_\alpha)_i(u_\alpha)_k(v_\beta)_j(v_\beta)_l,
\end{align*}
where $(u_\alpha)_i$ and $(v_\beta)_j$ denote the $i$-th and $j$-th components of $u_\alpha$ and $v_\beta$, respectively.

In particular, $P_{ij,kl}(A)=P_{il,kj}(A)$. Since $A$ was arbitrary, $\mathcal{K}_{ij,kl}$ vanishes identically on $X_\omega$ and hence belongs to $I_\omega$ by \cite[Proposition 3.3]{Ful}.

Conversely, suppose that $\mathcal{K}_{ij,kl}\in I_\omega$ for all $i<k$ and $j<l$. By Lemma \ref{lem41}, we have
\begin{align*}
\operatorname{tr}_{N_AX_\omega}\operatorname{Hess}f_{(\alpha,\beta)}(A)=0
\end{align*}
for every $(\alpha,\beta)\in\mathcal{D}(\omega)$ and $A\in X_\omega$. It follows from (\ref{trhess}) that $X_\omega$ is minimal. The main theorem then implies that $\omega$ is vexillary.
\end{proof}


\section{Curvature and pattern counting}\label{sec5}
\setcounter{equation}{0}
In this section, we relate various curvature quantities at $\omega\in X_\omega$ to pattern counts. We begin with an explicit formula for the second fundamental form at $\omega$.

\begin{lemma}\label{lem51}
Let $\omega\in\mathfrak{M}_{m,n}(\mathbb{R})$ be a partial permutation. For $V,W\in T_\omega X_\omega$, the second fundamental form is given by
\begin{align*}
\mathrm{II}_\omega(V,W)=\sum_{(\alpha,\beta)\in\mathcal{D}(\omega)}\sum_{\substack{r<\alpha,\, s<\beta\\ \omega_{rs}=1}}(V_{\alpha s}W_{r\beta}+W_{\alpha s}V_{r\beta})E_{\alpha\beta}.
\end{align*}
\end{lemma}
\begin{proof}
As in the proof of Lemma \ref{lem31}, we write $V=B\omega+\omega C$, where $B\in\mathfrak{M}_{m,m}(\mathbb{R})$ is lower triangular and $C\in\mathfrak{M}_{n,n}(\mathbb{R})$ is upper triangular. Consider the curve
\begin{align*}
\gamma(t)=(I_m+tB)\omega (I_n+tC),
\end{align*}
where $I_m$ and $I_n$ denote the identity matrices. For sufficiently small $|t|$, we have $I_m+tB\in B_m^{-}$ and $I_n+tC\in B_n^{+}$, so that $\gamma(t)\in X_\omega$. Since $\gamma(0)=\omega$ and $\gamma'(0)=V$, we obtain
\begin{align*}
\mathrm{II}_\omega(V,V)=P(\omega)(\gamma''(0))=2P(\omega)(B\omega C)=2\sum_{(\alpha,\beta)\in\mathcal{D}(\omega)}(B\omega C)_{\alpha\beta}E_{\alpha\beta}.
\end{align*}
We used the orthonormal basis given in Lemma \ref{lem31} in the last equality.

For each $(\alpha,\beta)\in\mathcal{D}(\omega)$, we have $\omega_{\alpha j}=0$ for $j\leq \beta$ and $\omega_{i\beta}=0$ for $i\leq \alpha$. Since $B$ is lower triangular and $C$ is upper triangular,
\begin{align*}
(B\omega C)_{\alpha\beta}=\sum_{\substack{r<\alpha,\, s<\beta\\ \omega_{rs}=1}}B_{\alpha r}C_{s \beta}.
\end{align*}
Moreover, for each $(r,s)$ satisfying $r<\alpha$, $s<\beta$, and $\omega_{rs}=1$, we have
\begin{align*}
V_{\alpha s}=(B\omega)_{\alpha s}=B_{\alpha r},\quad V_{r\beta}=(\omega C)_{r\beta}=C_{s\beta}.
\end{align*}
It follows that
\begin{align*}
\mathrm{II}_\omega(V,V)=2\sum_{(\alpha,\beta)\in\mathcal{D}(\omega)}\sum_{\substack{r<\alpha,\, s<\beta\\ \omega_{rs}=1}}V_{\alpha s}V_{r\beta}E_{\alpha\beta}.
\end{align*}
The lemma follows by polarization.
\end{proof}

Before turning to pattern counts, we use Lemma \ref{lem51} to give a simpler geometric proof of the necessity of vexillarity for minimality, based on the argument in \cite{LPY}.
\begin{prop}\label{prop52}
Let $\omega\in\mathfrak{M}_{m,n}(\mathbb{R})$ be a partial permutation. If $X_\omega$ is a minimal submanifold of $\mathfrak{M}_{m,n}(\mathbb{R})$, then $\omega$ is vexillary.
\end{prop}
\begin{proof}
Suppose that $\omega$ is not vexillary. Then there exist indices $a<b<c<d$ such that $\widetilde{\omega}(b)<\widetilde{\omega}(a)<\widetilde{\omega}(d)<\widetilde{\omega}(c)$. In particular, $(c,\widetilde{\omega}(d))\in\mathcal{D}(\omega)$, so that $c\leq m$ and $\widetilde{\omega}(d)\leq n$. Let
\begin{align*}
L:=I_m+E_{ba}+E_{ca},\quad U:=I_n+E_{\widetilde{\omega}(b)\widetilde{\omega}(d)}.
\end{align*}
We show that the mean curvature vector is nonzero at the point
\begin{align*}
A:=L\omega U=\omega+E_{b\,\widetilde{\omega}(a)}+E_{c\,\widetilde{\omega}(a)}+E_{b\,\widetilde{\omega}(d)}\in X_\omega.
\end{align*}

By Lemma \ref{lem31}, 
\begin{align*}
Z:=(L^{-1})^TE_{c\,\widetilde{\omega}(d)}(U^{-1})^T\in N_AX_\omega.
\end{align*}
Since the linear isomorphism $V\mapsto LVU$ preserves $X_\omega$, the second fundamental form transforms according to
\begin{align*}
\mathrm{II}_A(LVU, LWU)=P(A)(L\mathrm{II}_\omega(V,W) U)
\end{align*}
for $V,W\in T_\omega X_\omega$. Taking the inner product with $Z$ gives
\begin{align*}
\langle \mathrm{II}_A(LVU, LWU), Z\rangle=\langle L\mathrm{II}_\omega(V,W)U, Z\rangle=\langle \mathrm{II}_\omega(V,W), E_{c\,\widetilde{\omega}(d)}\rangle.
\end{align*}

Let $g$ denote the Gram matrix of the basis $\{ LE_{ij}U\mid (i,j)\in\mathcal{D}(\omega)^c\}$. Taking the trace and applying Lemma \ref{lem51}, we obtain
\begin{align}\label{HHHH}
\langle\vec{H}(A), Z\rangle= 2\sum_{\substack{r<c,\, s<\widetilde{\omega}(d)\\ \omega_{rs}=1}}(g^{-1})_{(c, s)(r, \widetilde{\omega}(d))}.
\end{align}
Here, $\vec{H}(A)$ denotes the mean curvature vector at $A\in X_\omega$, defined as the trace of the second fundamental form.

Let $R=\{a,b,c\}$ and $C=\{\widetilde{\omega}(b),\widetilde{\omega}(d)\}$. We have the orthogonal decomposition
\begin{align*}
\mathfrak{M}_{m,n}(\mathbb{R})=\mathcal{E}_{R\times C}\oplus \mathcal{E}_{R\times C^c}\oplus \mathcal{E}_{R^c\times C}\oplus \mathcal{E}_{R^c\times C^c}.
\end{align*}
The linear isomorphism $V\mapsto LVU$ preserves each summand. Thus, the Gram matrix $g$ and its inverse are block diagonal when the basis is ordered accordingly. It follows that
\begin{align*}
(g^{-1})_{(c, s)(r, \widetilde{\omega}(d))}=0
\end{align*}
unless $r\in R$ and $s\in C$. Hence, (\ref{HHHH}) reduces to
\begin{align*}
\langle\vec{H}(A), Z\rangle=2(g^{-1})_{(c, \widetilde{\omega}(b))(b, \widetilde{\omega}(d))}.
\end{align*}

With respect to the ordered basis
\begin{align*}
LE_{a\,\widetilde{\omega}(d)}U,\quad LE_{b\,\widetilde{\omega}(b)}U,\quad LE_{b\,\widetilde{\omega}(d)}U,\quad LE_{c\,\widetilde{\omega}(b)}U,
\end{align*}
the Gram matrix corresponding to the $R\times C$ block and its inverse are given by
\begin{align*}
\begin{pmatrix}
3 & 1 & 1 & 1\\
1 & 2 & 1 & 0\\
1 & 1 & 1 & 0\\
1 & 0 & 0 & 2
\end{pmatrix},\quad
\frac{1}{3}\begin{pmatrix}
2 & 0 & -2 & -1\\
0 & 3 & -3 & 0\\
-2 & -3 & 8 & 1\\
-1 & 0 & 1 & 2
\end{pmatrix},
\end{align*}
respectively. In particular,
\begin{align*}
\langle \vec{H}(A), Z\rangle=2(g^{-1})_{(c, \widetilde{\omega}(b))(b, \widetilde{\omega}(d))}=\frac{2}{3}\neq 0.
\end{align*}
Therefore, $X_\omega$ is not minimal.
\end{proof}

The formula in Lemma \ref{lem51} illustrates how curvature at $\omega\in X_\omega$ reflects the combinatorial structure of the Rothe diagram. In the remainder of this section, we focus on two particular patterns, $2143$ and $132$, whose avoidance characterizes vexillary and dominant permutations, respectively.

\subsection{The $2143$-pattern}
Let $\omega\in\mathfrak{M}_{m,n}(\mathbb{R})$ be a partial permutation. For its extension $\widetilde{\omega}$, define
\begin{align*}
\mathsf{P}_{2143}(\widetilde{\omega}):=\{(a,b,c,d)\mid a<b<c<d \text{ and }\widetilde{\omega}(b)<\widetilde{\omega}(a)<\widetilde{\omega}(d)<\widetilde{\omega}(c)\}.
\end{align*}
We denote the cardinality of $\mathsf{P}_{2143}(\widetilde{\omega})$ by $c_{2143}(\widetilde{\omega})$. 

\begin{thm}\label{thm53}
Let $\omega\in\mathfrak{M}_{m,n}(\mathbb{R})$ be a partial permutation. Then $\vec{H}$, $\nabla\vec{H}$, and $\nabla^2\vec{H}$ vanish at $\omega\in X_\omega$, and
\begin{align*}
|(\nabla^3\vec{H})_\omega|^2=24c_{2143}(\widetilde{\omega}).
\end{align*}
Here the covariant derivatives are taken with respect to the induced tangent and normal connections.
\end{thm}

This theorem also provides an alternative proof of the necessity of vexillarity for minimality.

\begin{lemma}\label{lem54}
For $A=L\omega U\in X_\omega$ with $L\in B_m^{-}$ and $U\in B_n^{+}$, the mean curvature vector is given by
\begin{align*}
\vec{H}(A)=2\sum_{(\alpha,\beta)\in\mathcal{D}(\omega)}\sum_{\substack{r<\alpha,\, s<\beta\\ \omega_{rs}=1}}(g^{-1})_{(\alpha, s)(r, \beta)}P(A)(LE_{\alpha\beta}U),
\end{align*}
where $g$ denotes the Gram matrix of the basis $\{LE_{ij}U\mid (i,j)\in\mathcal{D}(\omega)^c\}$.
\end{lemma}
\begin{proof}
As in the proof of Proposition \ref{prop52}, we have
\begin{align*}
\mathrm{II}_A(LVU, LWU)=P(A)(L\mathrm{II}_\omega(V,W) U)
\end{align*}
for $V, W\in T_\omega X_\omega$. The desired formula follows by taking the trace and applying Lemma \ref{lem51}.
\end{proof}

To compute the covariant derivatives of $\vec{H}$ at $\omega$, we choose a curve in $X_\omega$ as follows. Let $V\in T_\omega X_\omega$ and write $V=B\omega+\omega C$, where $B\in\mathfrak{M}_{m,m}(\mathbb{R})$ is lower triangular and $C\in\mathfrak{M}_{n,n}(\mathbb{R})$ is upper triangular. By the inverse function theorem, there exist smooth curves $L(t)\in B_m^{-}$ and $U(t)\in B_n^{+}$ satisfying
\begin{align*}
L(t)^TL(t)=I_m+t(B+B^T),\quad U(t)U(t)^T=I_n+t(C+C^T),
\end{align*}
with $L(0)=I_m$ and $U(0)=I_n$. Differentiating these identities at $t=0$ gives $L'(0)=B$ and $U'(0)=C$. Thus, the curve
\begin{align*}
A(t):=L(t)\omega U(t)\in X_\omega
\end{align*}
satisfies $A(0)=\omega$ and $A'(0)=V$.

Let $g(t)$ denote the Gram matrix of the basis
\begin{align*}
\{L(t)E_{ij}U(t)\mid (i,j)\in\mathcal{D}(\omega)^c\}
\end{align*}
of $T_{A(t)}X_\omega$. Its entries are given by
\begin{align*}
g(t)_{(i,j)(k,l)}&=\langle L(t)E_{ij}U(t), L(t)E_{kl}U(t)\rangle\\
&=\left(\delta_{ik}+t(B+B^T)_{ik}\right)\left(\delta_{jl}+t(C+C^T)_{jl}\right).
\end{align*}
Hence, $g(t)=I+tM+t^2N$, where $I$ is the identity matrix of size $|\mathcal{D}(\omega)^c|$ and $M$ and $N$ have entries
\begin{equation}\label{MNMN}
\begin{aligned}
M_{(i,j)(k,l)}&=(B+B^T)_{ik}\delta_{jl}+\delta_{ik}(C+C^T)_{jl},\\
N_{(i,j)(k,l)}&=(B+B^T)_{ik}(C+C^T)_{jl}.
\end{aligned}
\end{equation}

Differentiating the identity $g(t)g(t)^{-1}=I$ up to third order and evaluating at $t=0$ yields
\begin{align*}
(g^{-1})'(0)=-M,\quad (g^{-1})''(0)=2(M^2-N),
\end{align*}
and
\begin{align*}
(g^{-1})'''(0)=6(MN+NM-M^3).
\end{align*}
We use these identities and (\ref{MNMN}) to compute the derivatives of the entries of $g^{-1}$ appearing in Lemma \ref{lem54}.

\begin{lemma}\label{lem55}
For each $(\alpha,\beta)\in\mathcal{D}(\omega)$ and $(r,s)$ satisfying $r<\alpha$, $s<\beta$, and $\omega_{rs}=1$, we have
\begin{align*}
(g^{-1})(0)_{(\alpha,s)(r,\beta)}=(g^{-1})'(0)_{(\alpha,s)(r,\beta)}=(g^{-1})''(0)_{(\alpha,s)(r,\beta)}=0.
\end{align*}
\end{lemma}
\begin{proof}
Since $\alpha\neq r$ and $s\neq \beta$, it follows from $g(0)=I$ and (\ref{MNMN}) that
\begin{align*}
(g^{-1})(0)_{(\alpha,s)(r,\beta)}=I_{(\alpha,s)(r,\beta)}=0,\quad (g^{-1})'(0)_{(\alpha,s)(r,\beta)}=-M_{(\alpha,s)(r,\beta)}=0.
\end{align*}
A direct computation gives
\begin{align*}
(M^2)_{(\alpha,s)(r,\beta)}&=\sum_{(i,j)\in\mathcal{D}(\omega)^c}M_{(\alpha,s)(i,j)}M_{(i,j)(r,\beta)}\\
&=M_{(\alpha,s)(r,s)}M_{(r,s)(r,\beta)}\\
&=(B+B^T)_{\alpha r}(C+C^T)_{s\beta}\\
&=N_{(\alpha,s)(r,\beta)}.
\end{align*}
Thus,
\begin{align*}
(g^{-1})''(0)_{(\alpha,s)(r,\beta)}=2(M^2-N)_{(\alpha,s)(r,\beta)}=0.
\end{align*}
\end{proof}

\begin{lemma}\label{lem56}
For each $(\alpha,\beta)\in\mathcal{D}(\omega)$ and $(r,s)$ satisfying $r<\alpha$, $s<\beta$, and $\omega_{rs}=1$, we have
\begin{align*}
(g^{-1})'''(0)_{(\alpha,s)(r,\beta)}=6\sum_{\substack{(h,s)\in\mathcal{D}(\omega)\\ (h,\beta)\in\mathcal{D}(\omega)^c}}B_{\alpha h}B_{rh}C_{s\beta}+6\sum_{\substack{(r,j)\in\mathcal{D}(\omega)\\ (\alpha, j)\in\mathcal{D}(\omega)^c}}B_{\alpha r}C_{js}C_{j\beta}.
\end{align*}
\end{lemma}
\begin{proof}
By (\ref{MNMN}), we have
\begin{align*}
(MN+NM)_{(\alpha, s)(r,\beta)}&=\sum_{(i,j)\in\mathcal{D}(\omega)^c}(M_{(\alpha, s)(i,j)}N_{(i,j)(r,\beta)}+N_{(\alpha, s)(i,j)}M_{(i,j)(r,\beta)})\\
&=\sum_{(h,s)\in\mathcal{D}(\omega)^c}(B+B^T)_{\alpha h}(B+B^T)_{hr}(C+C^T)_{s\beta}\\
&\quad +\sum_{(h,\beta)\in\mathcal{D}(\omega)^c}(B+B^T)_{\alpha h}(B+B^T)_{hr}(C+C^T)_{s\beta}\\
&\quad +\sum_{(\alpha, j)\in\mathcal{D}(\omega)^c}(B+B^T)_{\alpha r}(C+C^T)_{sj}(C+C^T)_{j\beta}\\
&\quad +\sum_{(r, j)\in\mathcal{D}(\omega)^c}(B+B^T)_{\alpha r}(C+C^T)_{sj}(C+C^T)_{j\beta}.
\end{align*}
Similarly, since $(r,s)\in \mathcal{D}(\omega)^c$ and $(\alpha,\beta)\in\mathcal{D}(\omega)$, we obtain
\begin{align*}
(M^3)_{(\alpha, s)(r,\beta)}&=\sum_{(h,s)\in\mathcal{D}(\omega)^c}(B+B^T)_{\alpha h}(B+B^T)_{hr}(C+C^T)_{s\beta}\\
&\quad +\sum_{\substack{(h,s)\in\mathcal{D}(\omega)^c\\ (h,\beta)\in\mathcal{D}(\omega)^c}}(B+B^T)_{\alpha h}(B+B^T)_{hr}(C+C^T)_{s\beta}\\
&\quad +\sum_{(r,j)\in\mathcal{D}(\omega)^c}(B+B^T)_{\alpha r}(C+C^T)_{sj}(C+C^T)_{j\beta}\\
&\quad +\sum_{\substack{(r,j)\in\mathcal{D}(\omega)^c\\ (\alpha, j)\in\mathcal{D}(\omega)^c}}(B+B^T)_{\alpha r}(C+C^T)_{sj}(C+C^T)_{j\beta}.
\end{align*}

Subtracting the two identities gives
\begin{align*}
(MN+NM-M^3)_{(\alpha, s)(r,\beta)}&=\sum_{\substack{(h,s)\in\mathcal{D}(\omega)\\ (h,\beta)\in\mathcal{D}(\omega)^c}}(B+B^T)_{\alpha h}(B+B^T)_{hr}(C+C^T)_{s\beta}\\
&\quad +\sum_{\substack{(r,j)\in\mathcal{D}(\omega)\\ (\alpha, j)\in\mathcal{D}(\omega)^c}}(B+B^T)_{\alpha r}(C+C^T)_{sj}(C+C^T)_{j\beta}.
\end{align*}
We note that $(h,s)\in\mathcal{D}(\omega)$ implies $h<r$, while $(r,j)\in\mathcal{D}(\omega)$ implies $j<s$. Since $B$ is lower triangular and $C$ is upper triangular, the lemma follows from the above identity and $(g^{-1})'''(0)=6(MN+NM-M^3)$.
\end{proof}

For each $(\alpha,\beta)\in\mathcal{D}(\omega)$, let $\mathcal{S}_1(\omega)_{(\alpha,\beta)}$ and $\mathcal{S}_2(\omega)_{(\alpha,\beta)}$ denote the sets of $(r,s,h)$ and $(r,s,j)$ satisfying the hypotheses of Lemma \ref{lem56} together with the conditions in its first and second sums, respectively. That is,
\begin{align*}
\mathcal{S}_1(\omega)_{(\alpha,\beta)}&=\{(r,s,h)\mid r<\alpha, s<\beta, \omega_{rs}=1, (h,s)\in\mathcal{D}(\omega), (h,\beta)\in\mathcal{D}(\omega)^c\},\\
\mathcal{S}_2(\omega)_{(\alpha,\beta)}&=\{(r,s,j)\mid r<\alpha, s<\beta, \omega_{rs}=1, (r,j)\in\mathcal{D}(\omega), (\alpha,j)\in\mathcal{D}(\omega)^c\}.
\end{align*}
We then set
\begin{align*}
\mathcal{S}_1(\omega):=\bigcup_{(\alpha,\beta)\in\mathcal{D}(\omega)}\{(\alpha,\beta)\}\times \mathcal{S}_1(\omega)_{(\alpha,\beta)}
\end{align*}
and
\begin{align*}
\mathcal{S}_2(\omega):=\bigcup_{(\alpha,\beta)\in\mathcal{D}(\omega)}\{(\alpha,\beta)\}\times \mathcal{S}_2(\omega)_{(\alpha,\beta)}.
\end{align*}

\begin{lemma}\label{lem57}
There are bijections from $\mathcal{S}_1(\omega)$ and $\mathcal{S}_2(\omega)$ onto $\mathsf{P}_{2143}(\widetilde{\omega})$ given respectively by
\begin{align*}
((\alpha,\beta), (r,s,h))\mapsto (h, r, \alpha, \widetilde{\omega}^{-1}(\beta))
\end{align*}
and
\begin{align*}
((\alpha,\beta), (r,s,j))\mapsto (r, \widetilde{\omega}^{-1}(j), \alpha, \widetilde{\omega}^{-1}(\beta)).
\end{align*}
\end{lemma}
\begin{proof}
Suppose that $(\alpha,\beta)\in\mathcal{D}(\omega)$ and $(r,s,h)\in\mathcal{S}_1(\omega)_{(\alpha,\beta)}$. The conditions $(h,s)\in\mathcal{D}(\omega)$ and $\omega_{rs}=1$ imply that $h<r$, while $(\alpha,\beta)\in\mathcal{D}(\omega)$ gives $\alpha <\widetilde{\omega}^{-1}(\beta)$. Thus, 
\begin{align*}
h<r<\alpha<\widetilde{\omega}^{-1}(\beta).
\end{align*}

The conditions $(h,s)\in\mathcal{D}(\omega)$ and $(\alpha,\beta)\in\mathcal{D}(\omega)$ also give $\widetilde{\omega}(r)=s<\widetilde{\omega}(h)$ and $\beta<\widetilde{\omega}(\alpha)$, respectively. Since $(h,\beta)\in\mathcal{D}(\omega)^c$ and $h<\widetilde{\omega}^{-1}(\beta)$, we have $\widetilde{\omega}(h)<\beta$. Combining these inequalities yields
\begin{align*}
\widetilde{\omega}(r)<\widetilde{\omega}(h)<\beta<\widetilde{\omega}(\alpha).
\end{align*}
Hence, $(h, r, \alpha, \widetilde{\omega}^{-1}(\beta))\in\mathsf{P}_{2143}(\widetilde{\omega})$, and the first map is well-defined. We denote this map by $\Phi:\mathcal{S}_1(\omega)\to \mathsf{P}_{2143}(\widetilde{\omega})$.

Conversely, suppose that $(a,b,c,d)\in\mathsf{P}_{2143}(\widetilde{\omega})$. Then $(c,\widetilde{\omega}(d))\in\mathcal{D}(\omega)$, so that $c\leq m$ and $\widetilde{\omega}(d)\leq n$. In particular, 
\begin{align*}
b<c\leq m,\quad \widetilde{\omega}(b)<\widetilde{\omega}(d)\leq n,\quad \omega_{b,\widetilde{\omega}(b)}=1.
\end{align*}
Together with the fact that
\begin{align*}
(a,\widetilde{\omega}(b))\in\mathcal{D}(\omega),\quad (a,\widetilde{\omega}(d))\in\mathcal{D}(\omega)^c,
\end{align*}
this implies that
\begin{align*}
(b,\widetilde{\omega}(b), a)\in \mathcal{S}_1(\omega)_{(c,\widetilde{\omega}(d))}.
\end{align*}
We can therefore define a map $\Psi:\mathsf{P}_{2143}(\widetilde{\omega})\to \mathcal{S}_1(\omega)$ by
\begin{align*}
\Psi(a,b,c,d)=((c,\widetilde{\omega}(d)),(b,\widetilde{\omega}(b), a)).
\end{align*}
The identities $\Phi\circ\Psi=\operatorname{id}$ and $\Psi\circ\Phi=\operatorname{id}$ follow directly from the definitions. Hence, $\Phi$ is a bijection. A similar argument applies to the second map.
\end{proof}

We now compute the derivatives of $\vec{H}(A(t))$ at $t=0$.
\begin{lemma}\label{lem58}
For the curve $A(t)$ defined above, we have
\begin{align*}
(\vec{H}\circ A)(0)=(\vec{H}\circ A)'(0)=(\vec{H}\circ A)''(0)=0.
\end{align*}
Moreover,
\begin{align*}
(\vec{H}\circ A)'''(0)=12\sum_{(a,b,c,d)\in\mathsf{P}_{2143}(\widetilde{\omega})}V_{c\widetilde{\omega}(a)}V_{b\widetilde{\omega}(a)}V_{b\widetilde{\omega}(d)}E_{c\widetilde{\omega}(d)}.
\end{align*}
\end{lemma}
\begin{proof}
The first assertion follows immediately from Lemma \ref{lem54} and Lemma \ref{lem55}. Since $P(\omega)(E_{\alpha\beta})=E_{\alpha\beta}$ for $(\alpha,\beta)\in\mathcal{D}(\omega)$, these lemmas also give
\begin{align*}
(\vec{H}\circ A)'''(0)=2\sum_{(\alpha,\beta)\in\mathcal{D}(\omega)}\sum_{\substack{r<\alpha,\, s<\beta\\ \omega_{rs}=1}}(g^{-1})'''(0)_{(\alpha, s)(r, \beta)}E_{\alpha\beta}.
\end{align*}
Substituting the formula in Lemma \ref{lem56} yields
\begin{align*}
(\vec{H}\circ A)'''(0)&=12\sum_{(\alpha,\beta)\in\mathcal{D}(\omega)}\sum_{\substack{r<\alpha,\, s<\beta\\ \omega_{rs}=1}}\sum_{\substack{(h,s)\in\mathcal{D}(\omega)\\ (h,\beta)\in\mathcal{D}(\omega)^c}}B_{\alpha h}B_{rh}C_{s\beta}E_{\alpha\beta}\\
&\quad +12\sum_{(\alpha,\beta)\in\mathcal{D}(\omega)}\sum_{\substack{r<\alpha,\, s<\beta\\ \omega_{rs}=1}}\sum_{\substack{(r,j)\in\mathcal{D}(\omega)\\ (\alpha, j)\in\mathcal{D}(\omega)^c}}B_{\alpha r}C_{js}C_{j\beta}E_{\alpha\beta}.
\end{align*}

Applying the bijections in Lemma \ref{lem57}, we obtain
\begin{align*}
(\vec{H}\circ A)'''(0)&=12\sum_{(a,b,c,d)\in\mathsf{P}_{2143}(\widetilde{\omega})}B_{ca}B_{ba}C_{\widetilde{\omega}(b)\widetilde{\omega}(d)}E_{c\widetilde{\omega}(d)}\\
&\quad +12\sum_{(a,b,c,d)\in\mathsf{P}_{2143}(\widetilde{\omega})}B_{ca}C_{\widetilde{\omega}(b)\widetilde{\omega}(a)}C_{\widetilde{\omega}(b)\widetilde{\omega}(d)}E_{c\widetilde{\omega}(d)}\\
&=12\sum_{(a,b,c,d)\in\mathsf{P}_{2143}(\widetilde{\omega})}B_{ca}C_{\widetilde{\omega}(b)\widetilde{\omega}(d)}(B_{ba}+C_{\widetilde{\omega}(b)\widetilde{\omega}(a)})E_{c\widetilde{\omega}(d)}.
\end{align*}
Since $V=B\omega+\omega C$, we have
\begin{align*}
V_{c\widetilde{\omega}(a)}=B_{ca},\quad V_{b\widetilde{\omega}(a)}=B_{ba}+C_{\widetilde{\omega}(b)\widetilde{\omega}(a)},\quad V_{b\widetilde{\omega}(d)}=C_{\widetilde{\omega}(b)\widetilde{\omega}(d)}.
\end{align*}
Thus the lemma follows.
\end{proof}

We are now ready to prove Theorem \ref{thm53}.
\begin{proof}[Proof of Theorem \ref{thm53}]
We recall that if $\vec{H}$ and its covariant derivatives of orders less than $k$ vanish at $\omega$, then $(\nabla^k\vec{H})_\omega$ is symmetric and satisfies
\begin{align*}
(\nabla^k\vec{H})_\omega(V,\ldots,V)=(\vec{H}\circ A)^{(k)}(0).
\end{align*}
Applying this observation successively, together with Lemma \ref{lem58} and polarization, we conclude that $\vec{H}$, $\nabla\vec{H}$, and $\nabla^2\vec{H}$ vanish at $\omega$. Moreover, the same lemma gives
\begin{align*}
(\nabla^3\vec{H})_\omega(V,V,V)=(\vec{H}\circ A)'''(0)=12\sum_{(a,b,c,d)\in\mathsf{P}_{2143}(\widetilde{\omega})}V_{c\widetilde{\omega}(a)}V_{b\widetilde{\omega}(a)}V_{b\widetilde{\omega}(d)}E_{c\widetilde{\omega}(d)}.
\end{align*}

By polarization, we obtain
\begin{align*}
(\nabla^3\vec{H})_\omega(V_1,V_2,V_3)=2\sum_{(a,b,c,d)\in\mathsf{P}_{2143}(\widetilde{\omega})}\sum_{\sigma\in S_3}(V_{\sigma(1)})_{c\widetilde{\omega}(a)}(V_{\sigma(2)})_{b\widetilde{\omega}(a)}(V_{\sigma(3)})_{b\widetilde{\omega}(d)}E_{c\widetilde{\omega}(d)}.
\end{align*}
With respect to the orthonormal bases of the tangent and normal spaces given in Lemma \ref{lem31}, the only nonzero components of $(\nabla^3\vec{H})_\omega$ are therefore
\begin{align*}
\langle (\nabla^3\vec{H})_\omega(E_{c\widetilde{\omega}(a)}, E_{b\widetilde{\omega}(a)}, E_{b\widetilde{\omega}(d)}), E_{c\widetilde{\omega}(d)}\rangle=2,
\end{align*}
together with those obtained by permuting the three tangent vectors, where $(a,b,c,d)\in\mathsf{P}_{2143}(\widetilde{\omega})$.

The three tangent vectors $E_{c\widetilde{\omega}(a)}$, $E_{b\widetilde{\omega}(a)}$, and $E_{b\widetilde{\omega}(d)}$ are distinct and uniquely determine $(a,b,c,d)\in \mathsf{P}_{2143}(\widetilde{\omega})$. Hence, each element of $\mathsf{P}_{2143}(\widetilde{\omega})$ contributes exactly six distinct nonzero components, and we obtain
\begin{align*}
|(\nabla^3\vec{H})_\omega|^2=6\cdot 2^2c_{2143}(\widetilde{\omega})=24c_{2143}(\widetilde{\omega}).
\end{align*}
This completes the proof.
\end{proof}
\subsection{The $132$-pattern}
As in the previous subsection, we consider the set
\begin{align*}
\mathsf{P}_{132}(\widetilde{\omega}):=\{(a,b,c)\mid a<b<c \text{ and }\widetilde{\omega}(a)<\widetilde{\omega}(c)<\widetilde{\omega}(b)\}
\end{align*}
and denote its cardinality by $c_{132}(\widetilde{\omega})$.

\begin{thm}\label{thm55}
Let $\omega\in\mathfrak{M}_{m,n}(\mathbb{R})$ be a partial permutation. Then the second fundamental form and the scalar curvature of $X_\omega$ at $\omega$ satisfy
\begin{align*}
|\mathrm{II}_\omega|^2=-\operatorname{Scal}_\omega=2c_{132}(\widetilde{\omega}).
\end{align*}
\end{thm}
\begin{proof}
By Lemma \ref{lem31}, the sets
\begin{align*}
\{ E_{ij}\mid (i,j)\in\mathcal{D}(\omega)^c\},\quad \{ E_{\alpha\beta}\mid (\alpha,\beta)\in\mathcal{D}(\omega)\}
\end{align*}
form orthonormal bases of $T_\omega X_\omega$ and $N_\omega X_\omega$, respectively. Lemma \ref{lem51} shows that the only nonzero components of the second fundamental form at $\omega$ with respect to these bases are
\begin{align*}
\langle \mathrm{II}_\omega(E_{\alpha s}, E_{r\beta}), E_{\alpha\beta}\rangle=\langle \mathrm{II}_\omega(E_{r\beta}, E_{\alpha s}), E_{\alpha\beta}\rangle=1,
\end{align*}
where $(\alpha,\beta)\in\mathcal{D}(\omega)$, $r<\alpha$, $s<\beta$, and $\omega_{rs}=1$. We note that $(\alpha, s),(r,\beta)\in\mathcal{D}(\omega)^c$ for such indices. It follows that
\begin{align*}
|\mathrm{II}_\omega|^2=2\sum_{(\alpha,\beta)\in\mathcal{D}(\omega)}\sum_{\substack{r<\alpha,\, s<\beta\\ \omega_{rs}=1}}1=2\sum_{(\alpha,\beta)\in\mathcal{D}(\omega)}r_\omega(\alpha,\beta).
\end{align*}

By \cite[Lemma 3.1]{Weigandt},
\begin{align*}
c_{132}(\widetilde{\omega})=\sum_{(\alpha,\beta)\in\mathcal{D}(\widetilde{\omega})}r_{\widetilde{\omega}}(\alpha,\beta)=\sum_{(\alpha,\beta)\in\mathcal{D}(\omega)}r_\omega(\alpha,\beta).
\end{align*}
Combining these identities yields $|\mathrm{II}_\omega|^2=2c_{132}(\widetilde{\omega})$. Since $\vec{H}(\omega)=0$, the Gauss equation gives 
\begin{align*}
\operatorname{Scal}_\omega=-|\mathrm{II}_\omega|^2. 
\end{align*}
This completes the proof.
\end{proof}

Using this theorem, we can express Weigandt's lower bound for the sum of the coefficients of a Schubert polynomial in terms of curvature. Let $\mathfrak{S}_{\widetilde{\omega}}$ denote the Schubert polynomial associated with $\widetilde{\omega}$. By \cite[Theorem 1.2]{Weigandt}, we have
\begin{align*}
\mathfrak{S}_{\widetilde{\omega}}(1,\ldots,1)\geq 1+c_{132}(\widetilde{\omega}).
\end{align*}

Recall that $\mathfrak{S}_{\widetilde{\omega}}(1,\ldots,1)$ equals the degree of the complex matrix Schubert variety associated with $\omega$ (see \cite[Theorem 15.40]{MS}). Combining the above inequality with our theorem yields the following corollary, for which a direct geometric proof would be of interest.
\begin{cor}\label{cor56}
Let $\omega\in\mathfrak{M}_{m,n}(\mathbb{R})$ be a partial permutation. Then
\begin{align*}
\mathfrak{S}_{\widetilde{\omega}}(1,\ldots,1)\geq 1+\frac{1}{2}|\mathrm{II}_\omega|^2=1-\frac{1}{2}\operatorname{Scal}_\omega.
\end{align*}
\end{cor}



\end{document}